\documentclass[11pt]{amsart} 
\usepackage[utf8]{inputenc} 

\usepackage[margin=1in]{geometry} 
\usepackage{cite}
\usepackage[english]{babel}
\usepackage{color}
\usepackage{
    mathtools, 
    amsmath, 
    amssymb, 
    enumerate, 
    amsthm, 
    mathrsfs,
    yhmath
}
\usepackage{graphicx}
\usepackage[utf8]{inputenc}
\usepackage[export]{adjustbox}
\usepackage{wrapfig}
\usepackage{hyperref}
\usepackage[capitalize, noabbrev]{cleveref}
\usepackage{fancyhdr}
\usepackage{xcolor}
\usepackage{constants}
\usepackage{subfiles}
\usepackage{mathtools}
\mathtoolsset{showonlyrefs}

\renewcommand{\P}{\mathsf{P}}
\newcommand{\B}{\mathsf{B}}
\renewcommand{\L}{\mathsf{L}}

\newcommand{\A}{\mathsf{A}}
\newcommand{\Ent}[1]{\mathsf{Ent}_{#1}}

\newcommand{\mcX}{\mc{X}}
\newcommand{\mcL}{\mc{L}}
\newcommand{\mcB}{\mc{B}}
\newcommand{\tildeB}{\tilde{\mc{B}}}
\newcommand{\ric}{\mr{Ric}}
\newcommand{\var}{\mr{Var}}
\newcommand{\cov}{\mr{Cov}}
\newcommand{\tilt}{\rho_{\lambda}}
\newcommand{\tiltL}{\varrho_{\lambda}}
\newcommand{\tiltM}{\mu_{\lambda}}
\newcommand{\cyc}{\mr{Cyc}}
\newcommand{\norm}[1]{\left\lVert#1\right\rVert}

\newcommand{\lpnormX}[3]{\norm{#1}_{L^{#2}(#3)}}

\newcommand{\R}{\mathbb{R}}
\newcommand{\mc}[1]{\mathcal{#1}}
\newcommand{\mr}[1]{\mathrm{#1}}

\newcommand{\mb}{\mathbf}
\newcommand{\p}{\partial}
\newcommand{\abs}[1]{\left|#1\right|}
\newcommand{\paren}[1]{\left( #1 \right)}
\newcommand{\bparen}[1]{\left[#1\right]}
\newcommand{\cparen}[1]{\left\{#1\right\}}
\def\<{\langle}
\def\>{\rangle}
\numberwithin{equation}{section}
\usepackage{tikz,microtype}
\usepackage{placeins}
\usetikzlibrary{arrows.meta}

\newtheorem{thm}{Theorem}[section]
\Crefname{thm}{Theorem}{Theorem}

\newtheorem{lemma}[thm]{Lemma}

\newtheorem{prop}[thm]{Proposition}
\crefname{prop}{Proposition}{Proposition}

\newtheorem{corollary}[thm]{Corollary}
\crefname{corollary}{Corollary}{Corollary}

\newtheorem{assum}[thm]{Assumption}
\crefname{assum}{assumptions}{assumptions}
\Crefname{assum}{Assumptions}{Assumptions}

\theoremstyle{definition}
\newtheorem{defn}[thm]{Definition}

\title{Entropic Ricci Curvature of the Symmetric Group}
\author{Severin Nilsson, Martin Rapaport and Prasad Tetali}
\date{December 2026}

\begin{document}
\raggedbottom

\begin{abstract}
We determine the order of the entropic Ricci curvature of the
random-transposition walk on $\mc{S}_n$, with total jump rate normalized to one.
Its optimal curvature lower bound is of order $(n\log n)^{-1}$, exhibiting
a logarithmic separation from the optimal modified logarithmic Sobolev
constant. For the lower bound, we obtain a quantitative estimate on the
six-state blocks generated by overlapping transpositions. This estimate
retains the absolute log-density difference
on each edge. Combining it with
the exact contribution of repeated transpositions, before minimizing over
densities, yields a uniform bound and explains the logarithmic scale. The lower-bound method also extends to finite
3-transposition systems.
A separate variational test gives the matching upper bound.
\end{abstract}

\maketitle

\section{Introduction}

Ricci curvature is a fundamental geometric quantity on Riemannian manifolds, with important
consequences in probability theory and the study of convergence to equilibrium. Positive lower
Ricci curvature bounds imply functional inequalities, including Poincar\'e and logarithmic
Sobolev inequalities, and provide quantitative information on diffusion processes.
There are several complementary ways to characterize such bounds. In particular, the
work of Lott--Villani and Sturm~\cite{LV2009,Sturm2006} provides a synthetic characterization: on a suitable
Riemannian manifold, a lower bound \(\ric\geq\kappa\) is equivalent to
\(\kappa\)-convexity of the relative entropy
\[
  \Ent{}(\rho)=\int_M \rho\log\rho\,\mathrm d\operatorname{vol}
\]
along constant-speed Wasserstein geodesics. More precisely,
\[
  \Ent{}(\rho_t)\leq (1-t)\Ent{}(\rho_0)+t\Ent{}(\rho_1)
  -\frac\kappa2 t(1-t)W_2(\rho_0,\rho_1)^2,
  \qquad 0\leq t\leq1.
\]
This formulation uses the metric geometry of probability measures rather than a
pointwise differential definition of curvature.

Extending this perspective to a finite state space is not straightforward. In particular,
the classical \(W_2\)-space over a discrete state space is generally not geodesic.
Maas and Erbar--Maas introduced a different transport metric \(\mc{W}\), constructed from a
reversible Markov chain and the logarithmic mean. The associated heat flow is the
gradient flow of entropy, and entropic Ricci curvature is defined through geodesic
convexity of entropy in the metric \(\mc{W}\) \cite{EM2012,Maas2011}.
Positive lower curvature bounds yield useful functional inequalities, including
Poincar\'e, modified logarithmic Sobolev, and transport--entropy inequalities.

Despite these developments, the relationship between entropic curvature and sharp
functional inequalities for discrete chains remains incompletely understood.
Tensorization gives sharp curvature bounds for product chains such as the hypercube.
For interacting systems, Erbar, Maas and the third author obtained curvature bounds for
Bernoulli--Laplace and random-transposition models \cite{EMT2015}.
Fathi and Maas subsequently developed a systematic method inspired by the Bochner
approach \cite{FM2016}, which recovers these bounds in several examples.
For the random-transposition walk on \(\mc{S}_n\), Erbar, Maas and the
third author established the lower bound of order \(n^{-2}\) \cite[Theorem~1.2]{EMT2015}.

This raises a natural question: what is the correct order of the entropic Ricci curvature of the random-transposition walk on $\mc{S}_n$? In particular, is the previously known lower bound of order $n^{-2}$ close to optimal, or does the curvature behave more like the optimal modified logarithmic Sobolev constant, which is of order $n^{-1}$ ?

Our goal is to improve that estimate and determine the sharp order of the entropic Ricci
curvature of the random-transposition model, which we shall denote by \(\kappa_n\). Indeed, we aim to prove the following result.

\enlargethispage{\baselineskip}
\begin{thm}[Main result]\label{thm:main}
There exist numerical constants \(0<c<C<\infty\), independent of \(n\), such that
\[
  \frac{c}{n\log n}\leq \kappa_n\leq \frac{C}{n\log n},
  \qquad n\geq2.
\]
In particular, \(\kappa_n\asymp(n\log n)^{-1}\) as \(n\to\infty\).
\end{thm}
The key idea behind our lower bound is a refinement of the decomposition of Fathi--Maas by grouping the interactions of overlapping transpositions into six-state blocks, each isomorphic to \(K_{3,3}\). A quantitative estimate within each block, combined with the full contribution of repeated transpositions, yields the required lower bound. 

The upper bound is simpler since it only requires finding one suitable density-potential pair. Here the key idea is to simplify the problem by introducing exponential tilts and connecting it to concentration of measure which have well developed tools, see e.g., \cite{Samson2017}.

\subsection*{The six-state obstruction and its resolution}

The main obstacle to improving the previous curvature
bound already appears on a single six-state block
$B\cong K_{3,3}$, generated by overlapping transpositions.
Erbar, Maas and the third author
\cite[Lemma~5.2]{EMT2015} showed that the contribution
of such a block is nonnegative, but can be arbitrarily
small compared to its energy. More precisely, denoting
the corresponding quantities by $\B_{\mathrm{ov}}^B$
and $\A_B$, respectively, they constructed, for any $\epsilon > 0$, a density $\rho_{\epsilon}$ and a potential $\psi$ such that
\[
    \frac{
        \B_{\mathrm{ov}}^B(\rho_{\epsilon}, \psi)
    }{
        \A_B( \rho_{\epsilon}, \psi)
    }
    \longrightarrow 0,
    \qquad 
    \epsilon \to 0,
\]
showing that one can never hope for an inequality of the form $\B_{\mathrm{ov}}^B(\rho, \psi) \geq \kappa \A_B( \rho, \psi)$. Thus, the nonnegativity of the block contributions
alone cannot yield the desired improvement.

Our six-state estimate (Proposition~\ref{prop:lb-six-state})
provides a quantitative refinement of this result.
Rather than seeking a uniform lower bound, we develop a weighted inequality. Although this weight inequality loses a factor of order $(1+\ell)^{-1}$, where $\ell$ denotes the absolute
difference of the logarithms of the densities at the
endpoints of the edge, the crucial observation is that the contribution
of repeated transpositions behaves in the opposite way and grows with $\ell$, i.e., see Lemma~\ref{lem:lb-diagonal}. Thus, when the six-state estimate becomes weaker,
the diagonal contribution becomes stronger.
Since each transposition edge belongs to exactly
$n-2$ six-state blocks, adding the block and
diagonal contributions before minimizing over
densities gives,
\[
    \kappa_n
    \geq
    \binom{n}{2}^{-1}
    \inf_{t\ge0}
    \paren{ 1+ \frac{\sinh t}{t} + \frac{c_0(n-2)}{1+t} }
    \geq
    \frac{c}{ n \log n}.
\]
For large $n$, the contribution of overlapping transpositions supply the
required gain at differences up to order $\log n$,
while the diagonal controls larger differences.
Minimizing the two contributions separately would
retain only a bound of order $n^{-2}$.

This also distinguishes the entropic curvature scale
from that of the modified logarithmic Sobolev constant,
known to be of order $n^{-1}$ for the normalized
random-transposition walk \cite[Example~3.12]{BT2006}.
Thus a positive entropic curvature bound need not have
the same order as the optimal modified logarithmic
Sobolev constant.

Our approach also extends beyond the symmetric group.
The same six-state mechanism applies to finite groups
with conjugation-invariant generating sets of involutions,
provided that any two distinct generators either commute
or generate a copy of $S_3$. The resulting curvature bound is stated in Corollary~\ref{cor:three-transposition}.

\subsection*{Related work}

Eriksson's preprint~\cite{Eriksson2026}, posted on
10 December 2026, independently establishes the same
asymptotic curvature scale. For transparency, we note that our two-sided
estimate and its proofs were already contained in a
draft circulated among the authors in September 2026.

The random-transposition walk is a classical model
in the study of mixing and functional inequalities;
see~\cite{BT2006,DS1981,DSC1996,Teyssier2020}.
Other notions of discrete curvature include those
of Bakry--\'Emery, Ollivier, Lin--Lu--Yau, and
Steinerberger
\cite{BE1985,CLP2020,LLY2011,Ollivier2009,Steinerberger2023}.
A different notion of entropic curvature, based on
entropy convexity along zero-temperature
Schr\"odinger bridges, was introduced by
Samson~\cite{Samson2022} and further studied by
the second author and Samson~\cite{RS2023}.
This framework involves a different transport geometry
from the logarithmic-mean metric considered here.

Related entropy-decay and curvature estimates based on
coupling methods appear in~\cite{Conforti2022,Pedrotti2025}.
Transport--entropy inequalities on permutation groups
were studied by Samson~\cite{Samson2017}, while a curved
Brunn--Minkowski inequality on the symmetric group was
established in~\cite{NNS2016}.
Our approach exploits the six-state geometry
of overlapping transpositions and the complementary
behavior of the block and diagonal contributions.

\section{Preliminaries} \label{sec:setting}

\subsection{The setting}
Let $\mc X$ be a finite state space and let
$Q:\mc X\times\mc X\to[0,\infty)$ be an irreducible Markov kernel,
so that $\sum_y Q(x,y)=1$. We denote its unique stationary probability
measure by $\pi$, which we further assume is reversible, i.e., the following detailed balance condition holds:
\[
    Q(x, y) \pi(x) = Q(y, x) \pi(y), \qquad \forall x, y \in \mc{X}.
\]
For functions $F, G : \mcX \to \R$ we write
\[
    \pi \bparen{ F(x) } = \sum_{x \in \mcX} F(x) \pi(x),
    \qquad
    \< F, G \>_{\pi} = \pi \bparen{ F(x) G(x) },
\]
and let $\mc{P}(\mc{X})$ denote the set of probability densities with respect to $\pi$ on $\mc{X}$,
\[
    \mc{P}(\mc{X})
    =
    \cparen{ \rho : \mc{X} \to [0,\infty) : \pi \bparen{ \rho(x) } = 1 }.
\]
We denote its strictly positive subset by $\mc{P}_*(\mcX)$. For $\rho \in \mc{P}(\mcX)$, we write
\[
    \Ent{\pi}(\rho) = \pi \bigl[ \rho(x) \log \rho(x) \bigr],
\]
with the convention $0\log0=0$.
The metric $\mc{W}$ is then defined by
\[
    \mc{W}(\rho_0, \rho_1)^2
    =
    \inf_{(\rho, \psi) \in \mc{A}}
    \cparen{
        \frac{1}{2} \sum_{x, y \in \mc{X}} \int_0^1 (\psi_t(x) - \psi_t(y))^2 \widehat{\rho}_t(x, y) Q(x, y) \pi(x) \, dt
    }.
\]
Here the admissibility class $\mc{A}$ consists of all pairs $(\rho,\psi)$, where $\rho : [0, 1] \to \mc{P}(\mc{X})$ is a piecewise $C^1$ curve and $\psi : [0, 1] \to \R^{\mc{X}}$ is a measurable family of potentials with finite action, satisfying the discrete continuity equation
\[
    \begin{cases}
        \p_t \rho_t(x)
        +
        \sum_{y \in \mc{X}} (\psi_t(y) - \psi_t(x)) \widehat{\rho}_t(x, y) Q(x, y) = 0, \\
        \rho(0) = \rho_0, \qquad \rho(1) = \rho_1.
    \end{cases}
\]
Above we used the shorthand notation $\widehat{\rho}$ for the logarithmic mean of the density at the endpoints of an edge:
\[
    \widehat{\rho}(x,y)
    =
    \theta(\rho(x), \rho(y)),
    \qquad \rho \in \mc{P}(\mc{X}),
\]
where $\theta$ is the logarithmic mean,
\[
    \theta(a, b) = \int_0^1 a^{1 - s} b^s \, ds
    =
    \frac{a - b}{\log a - \log b},
    \qquad a,b>0,\quad a\ne b.
\]
We set $\theta(a,a)=a$ and extend $\theta$ continuously to $[0,\infty)^2$.
The idea behind the metric $\mc{W}$ is a modified Benamou--Brenier formula in which the logarithmic mean compensates for the lack of a discrete chain rule. From the perspective of Otto calculus, $\mc{W}$ induces a natural Riemannian structure on $\mc{P}_*(\mcX)$. The connection to the Benamou--Brenier formula can be seen as follows. For $\Psi, \Phi : \mcX \times \mcX \to \R$, write
\[
    \< \Psi, \Phi \>_{\rho}
    =
    \frac{1}{2} \pi \bparen {\sum_{y \in \mcX}
        \Psi(x, y) \Phi(x, y) \widehat{\rho}(x, y) Q(x, y)
    },
\]
and let $\nabla$ denote the discrete gradient,
\[
    \nabla \psi(x, y) = \psi(y) - \psi(x).
\]
We introduce the divergence operator
\[
    \nabla \cdot \Psi(x) =
    \frac{1}{2} \sum_{y \in \mcX} \bigl( \Psi(x, y) - \Psi(y, x) \bigr) Q(x, y).
\]
The discrete continuity equation can then be rewritten in the more familiar form
\[
    \p_t\rho_t + \nabla \cdot ( \widehat{\rho}_t \, \nabla \psi_t ) = 0,
\]
and $\mc{W}$ is the Riemannian distance induced on $\mc{P}_*(\mcX)$ by the inner product $\< \cdot, \cdot \>_{\rho}$. In fact, for a strictly positive smooth curve $(\rho_t)_{t \in [0, 1]}$, there exists a unique discrete gradient $(\nabla \psi_t)_{t \in [0, 1]}$ such that the continuity equation holds; see~\cite{Maas2011}. The potential $\psi_t$ is determined up to an additive constant. As in the continuous setting, the tangent space is therefore naturally identified with the collection of discrete gradients, and the heuristic from Otto calculus that $\p_t \rho_t$ is the ``vertical'' tangent vector, while $\nabla \psi_t$ is the ``horizontal'' tangent vector, still holds.

To keep the spirit of the Lott--Sturm--Villani theory, the crucial point is that the heat flow associated with $Q$ should be the gradient flow of entropy relative to $\mc{W}$. This is indeed the case, and the logarithmic mean plays a special role in making it happen. This result goes back to the original work of Maas~\cite{Maas2011}. We include a sketch of the derivation since the computations are illustrative and can be made rigorous directly in this finite-dimensional setting. We write $\L$ for the generator associated with $Q$,
\[
    \L \psi(x) = \sum_{y \in \mcX} Q(x, y) \nabla \psi(x, y),
\]
and write $\P_t = e^{t\L}$ for the heat semigroup. Suppose that a strictly positive density $\rho_t$, $t \geq 0$, evolves according to the heat flow,
\[
    \p_t \rho_t = \L \rho_t.
\]
Computing the time derivative of entropy along $\rho_t$, we find
\[
\begin{aligned}
    \frac{d}{dt} \Ent{\pi}(\rho_t)
    &= \pi \bparen{ \p_t \rho_t (\log \rho_t + 1) }\\
    &= \pi \bparen{ \L \rho_t (\log \rho_t + 1) }
     = \pi \bparen{ \L \rho_t \, \log \rho_t },
\end{aligned}
\]
where the last equality uses stationarity. Now the logarithmic mean satisfies
\[
    \widehat{\rho}(x,y)\nabla\log\rho(x,y)=\nabla\rho(x,y).
\]
Using reversibility to integrate by parts therefore gives
\[
    \frac{d}{dt}\Ent{\pi}(\rho_t)
    =-\frac12\sum_{x,y\in\mcX}
       \nabla\rho_t(x,y)\nabla\log\rho_t(x,y)Q(x,y)\pi(x)
    =-\<\nabla\log\rho_t,\nabla\log\rho_t\>_{\rho_t}.
\]
More generally, along any strictly positive curve satisfying the continuity equation,
\[
    \frac{d}{dt}\Ent{\pi}(\rho_t)
    =\<\nabla\log\rho_t,\nabla\psi_t\>_{\rho_t}.
\]
Thus the gradient of entropy is represented by $\nabla\log\rho$. Its negative gradient flow has potential $\psi_t=-\log\rho_t$, and the continuity equation becomes
\[
    \p_t\rho_t
    =\nabla\cdot(\widehat\rho_t\nabla\log\rho_t)
    =\nabla\cdot\nabla\rho_t
    =\L\rho_t,
\]
which is precisely the heat equation.

The Riemannian structure on $\mc{P}_*(\mcX)$ also allows us to write down the geodesic equations explicitly; see~\cite{EM2012,Maas2011}. Namely, if $(\rho_t, \nabla \psi_t)_{t \in [0, 1]}$ represents a strictly positive constant-speed geodesic with respect to $\mc{W}$, then, in addition to the discrete continuity equation, it satisfies
\[
    \p_t \psi_t(x) = -\frac{1}{2} \sum_{y \in \mcX} (\nabla \psi_t(x, y))^2 Q(x, y) \p_1 \widehat{\rho}_t(x, y),
\]
after a suitable choice of the time-dependent additive constant in $\psi_t$. Here
\[
    \widehat\rho_i(x,y)=\p_i \widehat{\rho}(x, y)
    = (\p_i \theta)(\rho(x), \rho(y)),
    \qquad \rho\in\mc{P}_*(\mcX),\quad i\in\{1,2\}.
\]
We can now formulate the discrete counterpart of the Lott--Sturm--Villani curvature condition.
\begin{defn}
We say that the Markov triple $(\mcX, Q, \pi)$ has (entropic) Ricci curvature bounded from below by $\kappa \in \R$ if, for all constant-speed $\mc{W}$-geodesics $(\rho_t)_{t \in [0, 1]}$ and all $t \in [0, 1]$,
\[
    \Ent{\pi}(\rho_t)
    \leq
    (1 - t)\,\Ent{\pi}(\rho_0)
    +
    t\,\Ent{\pi}(\rho_1)
    -
    \frac{\kappa}{2}t(1 - t)\mc{W}(\rho_0, \rho_1)^2.
\]
In this case we write $\ric(\mcX, Q, \pi) \geq \kappa$.
\end{defn}

\subsection{The Bochner Approach} \label{sec:bochner-approach}

In the continuous setting, the second derivative of entropy along a constant-speed $W_2$-geodesic is given formally by
\[
    \frac{d^2}{dt^2} \Ent{}(\rho_t)
    =
    \int_M
      \left(
        -\nabla\psi_t\cdot\nabla\Delta\psi_t
        +\frac12\Delta(\abs{\nabla\psi_t}^2)
      \right)\rho_t\,d\mr{vol},
\]
where $(\rho_t,\nabla\psi_t)$ solves the continuity equation
\[
    \p_t \rho_t + \nabla \cdot (\rho_t \nabla \psi_t) = 0
\]
and $\psi_t$ solves the Hamilton--Jacobi equation
\[
    \p_t \psi_t + \frac12\abs{\nabla\psi_t}^2 = 0.
\]
Using the Bochner identity,
\[
    -\nabla\psi_t\cdot\nabla\Delta\psi_t
    +\frac12\Delta(\abs{\nabla\psi_t}^2)
    =\abs{\nabla^2\psi_t}_{\mathrm{HS}}^2
      +\mr{Ric}(\nabla\psi_t,\nabla\psi_t),
\]
yields $\kappa$-convexity of entropy provided that $\mr{Ric}\geq\kappa$. This is the so-called Bochner method: a lower bound on curvature follows by estimating the Hessian of entropy from below by $\kappa$ times the squared speed of the geodesic,
\[
    \frac{d^2}{dt^2}\Ent{}(\rho_t)
    \geq\kappa\int_M\abs{\nabla\psi_t}^2\rho_t\,d\mr{vol}.
\]
In the discrete setting this approach does not apply directly, since the classical Bochner identity is unavailable and the second derivative of entropy along a geodesic takes a more complicated form. Nevertheless, the same strategy remains valid. Indeed, for a strictly positive density $\rho$, set
\[
    \widehat{\L\rho}(x,y)
    =\widehat\rho_1(x,y)\L\rho(x)
     +\widehat\rho_2(x,y)\L\rho(y),
\]
and define the action and the Bochner form by
\begin{equation}\label{eq:bochner-forms}
\begin{aligned}
    \A(\rho,\psi)
    &=\<\nabla\psi,\nabla\psi\>_\rho,\\
    \mcB(\rho,\psi)
    &=\frac14\sum_{x,y\in\mcX}
       \widehat{\L\rho}(x,y)(\nabla\psi(x,y))^2Q(x,y)\pi(x)
       -\<\nabla\psi,\nabla\L\psi\>_\rho.
\end{aligned}
\end{equation}
Along a strictly positive constant-speed geodesic $(\rho_t,\psi_t)$, these quantities are its squared speed and the second derivative of entropy, respectively:
\[
    \A(\rho_t,\psi_t)=\mc W(\rho_0,\rho_1)^2,
    \qquad
    \frac{d^2}{dt^2}\Ent{\pi}(\rho_t)=\mcB(\rho_t,\psi_t).
\]
The Hessian characterization of entropic Ricci curvature
\cite[Theorem~4.4]{EM2012} therefore gives
\begin{equation}\label{eq:bochner-criterion}
    \ric(\mcX,Q,\pi)\geq\kappa
    \quad\Longleftrightarrow\quad
    \mcB(\rho,\psi)\geq\kappa\A(\rho,\psi)
    \quad\text{for every }\rho>0\text{ and }\psi:\mcX\to\R.
\end{equation}
Both forms are homogeneous of degree one in $\rho$, so the criterion can be stated for arbitrary strictly positive functions without the normalization $\pi[\rho]=1$. The method of Fathi--Maas~\cite{FM2016}, recalled in the next section, provides a systematic way to estimate the Bochner form.

\section{Block Decomposition} \label{sec:block-decomposition}

We recall the Fathi--Maas decomposition used to isolate a nonnegative contribution from commuting moves. In our application, the auxiliary function $R$ selects disjoint transposition pairs; repeated and overlapping pairs remain to be estimated in Section~\ref{sec:lower-bounds}. Let $G$ denote a set of maps from $\mcX$ to itself representing the allowed moves, and let $c : \mcX \times G \to \R_+$ denote the jump rates.

\begin{defn}
The pair $(G, c)$ is called a representation of $\mcL$ if the following properties are satisfied:
\begin{enumerate}
    \item The generator $\mcL$ can be written as 
    \[
        \mcL \psi(\eta) = \sum_{\delta \in G} \nabla_{\delta} \psi(\eta) c(\eta, \delta),
    \]
    where $\nabla_{\delta} \psi(\eta) := \psi(\delta \eta) - \psi(\eta)$.
    \item For any $\delta \in G$ there exists a unique $\delta^{-1} \in G$ such that $\delta^{-1}(\delta \eta) = \eta$ whenever $c(\eta, \delta) > 0$.
    \item For every $F : \mcX \times G \to \R$,
    \[
        \pi \bparen{ \sum_{\delta \in G} F(\eta, \delta) c(\eta, \delta) }
        =
        \pi \bparen{ \sum_{\delta \in G} F(\delta \eta, \delta^{-1}) c(\eta, \delta) }.
    \]
\end{enumerate}
\end{defn}

\begin{assum} \label{assum:R}
There exists a function $R : \mcX \times G \times G \to \R_+$ such that 
\begin{enumerate}
    \item $R(\eta, \gamma, \delta) = R(\eta, \delta, \gamma)$ for all $\eta \in \mcX$ and $\delta, \gamma \in G$.
    \item For all bounded functions $\psi : \mcX \times G \times G \to \R$,
    \[
        \pi \bparen{ \sum_{\gamma, \delta \in G} \psi(\eta, \gamma, \delta) R(\eta, \gamma, \delta) }
        =
        \pi \bparen{ \sum_{\gamma, \delta \in G} \psi(\delta \eta, \gamma, \delta^{-1}) R(\eta, \gamma, \delta) }.
    \]
    \item For all $\eta \in \mcX$ and $\delta, \gamma \in G$ such that $R(\eta, \gamma,\delta) > 0$ we have $\gamma \delta \eta = \delta \gamma \eta$.
\end{enumerate}
\end{assum}

\begin{lemma}[Fathi--Maas {\cite[Lemma~3.3]{FM2016}}]
Assume Assumption\ref{assum:R}. Let $\varphi,\psi:\mcX\to\R$ be bounded and let $\alpha:\mcX\times\mcX\to\R$ be symmetric. Then
\[
    \pi \bparen{ \sum_{\gamma, \delta \in G}
        R(\eta, \gamma, \delta) 
        \alpha(\eta, \delta \eta) 
        \nabla_{\delta} \varphi(\eta)
        \nabla_{\gamma} \psi(\eta)
    }
    =
    \frac{1}{4}
    \pi \bparen{ \sum_{\gamma, \delta \in G}
        R(\eta, \gamma, \delta) 
        \nabla_{\gamma} \bigl[ \alpha(\eta, \delta \eta) \nabla_{\delta} \varphi(\eta) \bigr]
        \nabla_{\delta} \nabla_{\gamma} \psi(\eta)
    }
\]
\end{lemma}

\begin{prop}[Fathi--Maas {\cite[Theorem~3.5]{FM2016}}]\label{prop:block-bochner}
Assume that $R$ satisfies Assumption \ref{assum:R}, and let 
\[
    \Gamma(\eta, \gamma, \delta) := 
    c(\eta, \delta)c(\eta, \gamma) - R(\eta, \gamma, \delta).
\]
For every strictly positive density $\rho$ and every $\psi:\mcX\to\R$, we have
\[
    \mcB(\rho, \psi) \geq \bigl( \tildeB_1 + \tildeB_2 + \tildeB_3\bigr)(\rho, \psi)
\]
where
\[
    \tildeB_1
    := 
    \pi \bparen{ \sum_{\delta, \gamma \in G}
        \Gamma(\eta, \gamma, \delta) \widehat{\rho}(\eta, \delta \eta) \nabla_{\delta} \psi(\eta) \nabla_{\gamma} \psi(\eta)
    },
\]
\[
    \tildeB_2
    := 
    \frac12
    \pi \bparen{ \sum_{\delta, \gamma \in G}
        \Gamma(\eta, \gamma, \delta)
        \bigl( \nabla_{\delta} \psi(\eta) \bigr)^2 
        \widehat{\rho}_1(\eta, \delta \eta) \nabla_{\gamma} \rho(\eta)
    },
\]
and
\[
    \tildeB_3
    := 
    \frac{1}{4}
    \pi \bparen{ \sum_{\delta, \gamma \in G}
        R(\eta, \gamma, \delta) \widehat{\rho}(\eta, \delta \eta) 
        \bigl( \nabla_{\gamma} \nabla_{\delta}  \psi(\eta) \bigr)^2
    }.
\]
\end{prop}

Since $R\geq0$, the term $\tildeB_3$ is nonnegative. For the random
transposition walk, we will choose $R$ to account for pairs of disjoint
transpositions. The remaining terms will be organized into diagonal
contributions and blocks generated by overlapping transpositions.

\section{Lower bound}\label{sec:lower-bounds}

\definecolor{lbblue}{RGB}{33,79,112}
\definecolor{lbred}{RGB}{156,76,48}
\definecolor{lbgray}{RGB}{170,179,186}
\tikzset{
 lb vertex/.style={circle,draw=black,fill=white,inner sep=1.9pt,line width=.55pt},
 lb edge/.style={draw=lbgray,line width=.55pt},
 lb strong/.style={draw=lbblue,line width=1.15pt},
 lb deficit/.style={draw=lbred,line width=1.15pt},
 lb arrow/.style={-{Stealth[length=1.8mm,width=1.35mm]},shorten >=2pt,shorten <=2pt},
 lb label/.style={font=\small,inner sep=2pt,fill=white}
}

We now apply the decomposition of Section~\ref{sec:block-decomposition} to the random transposition walk on the symmetric group $\mc{S}_n$ for some $n \geq 2$. That is, we view $\mc{S}_n$ to be the set of all permutations of $[n] = \cparen{1, \ldots, n }$ and say that $x$ is a neighbor to $y$ if there exists a transposition $\tau$, i.e., $\tau$ swaps two coordinates and leaves the rest fixed, such that $y = \tau x$. In this case we write $x \sim y$. The random walk is then given by the kernel 
\[
	Q(x, y) 
	=
	\begin{cases}
	\frac{1}{d} \quad& \text{if $x \sim y$,} \\
	0 \quad& \text{otherwise,}
	\end{cases}
\]
where $d = \binom{n}{2}$. The kernel $Q$ is irreducible and the stationary measure $\pi$ is the uniform measure, 
\[
	\pi(x) = \frac{1}{n !},
\]
which we note is clearly reversible. The associated the generator is given by
\begin{equation}\label{eq:lb-generator}
  \L\psi(x)=\frac1d\sum_{\tau\in T_n}
  \bigl(\psi(\tau x)-\psi(x)\bigr).
\end{equation}
We identify any transposition by the indices it swaps, i.e, we write $\tau = (i j)$ is $\tau$ swaps $i$ and $j$, and we let $T_n$ denote the set of transpositions. 

\begin{thm}\label{thm:lower-bound}
For every $n\ge2$,
\begin{equation}\label{eq:lb-main}
  \kappa_n\ge
  \frac{2c_0}{n\bigl(1+\log(n-1)\bigr)}
  \ge\frac{c_0}{n\log n},
  \qquad c_0=\frac1{10368}.
\end{equation}
\end{thm}

Throughout, $\rho:\mc{S}_n\to(0,\infty)$ and $\psi:\mc{S}_n\to\R$.
By homogeneity in $\rho$, we need not impose $\pi[\rho]=1$.
We use the logarithmic mean $\theta$ from Section~\ref{sec:setting}.

The aim is to bound $\mcB(\rho,\psi)$ below by a uniform multiple of
$\A(\rho,\psi)$. The proof keeps the logarithmic difference
$t=|\log\rho(y)-\log\rho(x)|$ visible on each edge $\{x,y\}$.
The diagonal contribution grows with $t$, while the local bound from
overlapping transpositions decreases with $t$. Since each edge belongs
to $n-2$ six-state blocks, their combination will give
\begin{equation}\label{eq:lb-strategy}
 \kappa_n\ge\frac1d\inf_{t\ge0}\Phi_n(t),
 \qquad
 \Phi_n(t)=
 \underbrace{1+\frac{\sinh t}{t}}_{\text{diagonal}}
 +\underbrace{\frac{c_0(n-2)}{1+t}}_{\text{overlapping blocks}},
\end{equation}
with $\sinh t/t=1$ at $t=0$.
For $n\ge3$, a split at $t=\log(n-1)$ bounds the infimum below by a
constant times $n/\log n$, giving the theorem after division by $d$.
The two contributions are added before taking this uniform bound. We proceed in three steps: decompose the Bochner form and compute the
diagonal, prove the estimate on a six-state block, and sum the block
contributions. The local estimate is the main part of the proof.

\subsection{Decomposition and the exact diagonal}
\label{subsec:lb-reduction}

We first locate the two contributions in~\eqref{eq:lb-strategy}
within the Bochner form. Each term involves a state $x$ and two
transpositions; their support pattern determines its role in the proof.

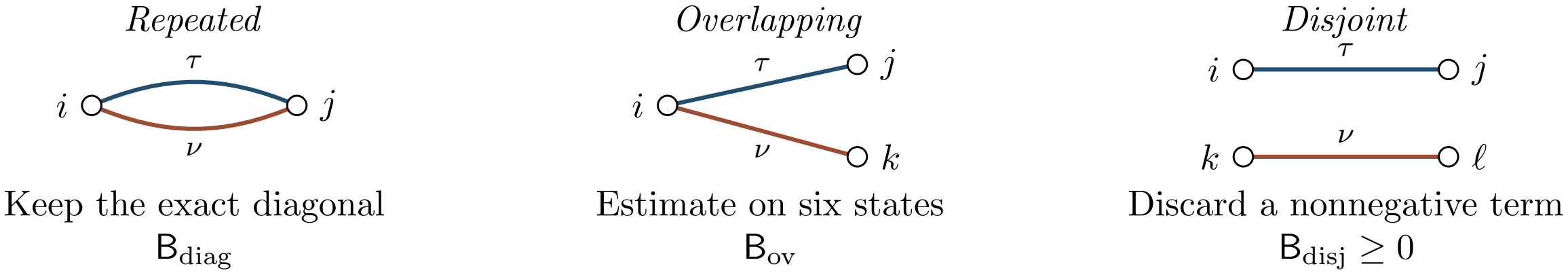
\begin{figure}[!htbp]
\centering
\begin{minipage}[t]{.32\textwidth}
\centering\small
\textit{Repeated}\par\smallskip
\begin{tikzpicture}[x=1cm,y=1cm]
 \useasboundingbox (-.32,-.10) rectangle (2.32,1.10);
 \coordinate (i) at (0,.55);
 \coordinate (j) at (2,.55);
 \draw[lb strong] (i) to[bend left=23]
   node[above,font=\scriptsize] {$\tau$} (j);
 \draw[lb deficit] (i) to[bend right=23]
   node[below,font=\scriptsize] {$\nu$} (j);
 \node[lb vertex,label=left:$i$] at (i){};
 \node[lb vertex,label=right:$j$] at (j){};
\end{tikzpicture}\par
Keep the exact diagonal\par
$\B_{\mathrm{diag}}$
\end{minipage}\hfill
\begin{minipage}[t]{.32\textwidth}
\centering\small
\textit{Overlapping}\par\smallskip
\begin{tikzpicture}[x=1cm,y=1cm]
 \useasboundingbox (-.32,-.10) rectangle (2.32,1.10);
 \coordinate (i) at (0,.55);
 \coordinate (j) at (1.85,.95);
 \coordinate (k) at (1.85,.05);
 \draw[lb strong] (i)--node[above,font=\scriptsize] {$\tau$}(j);
 \draw[lb deficit] (i)--node[below,font=\scriptsize] {$\nu$}(k);
 \node[lb vertex,label=left:$i$] at (i){};
 \node[lb vertex,label=right:$j$] at (j){};
 \node[lb vertex,label=right:$k$] at (k){};
\end{tikzpicture}\par
Estimate on six states\par
$\B_{\mathrm{ov}}$
\end{minipage}\hfill
\begin{minipage}[t]{.32\textwidth}
\centering\small
\textit{Disjoint}\par\smallskip
\begin{tikzpicture}[x=1cm,y=1cm]
 \useasboundingbox (-.32,-.10) rectangle (2.32,1.10);
 \coordinate (i) at (0,.90);
 \coordinate (j) at (2,.90);
 \coordinate (k) at (0,.05);
 \coordinate (l) at (2,.05);
 \draw[lb strong] (i)--node[above,font=\scriptsize] {$\tau$}(j);
 \draw[lb deficit] (k)--node[above,font=\scriptsize] {$\nu$}(l);
 \node[lb vertex,label=left:$i$] at (i){};
 \node[lb vertex,label=right:$j$] at (j){};
 \node[lb vertex,label=left:$k$] at (k){};
 \node[lb vertex,label=right:$\ell$] at (l){};
\end{tikzpicture}\par
Discard a nonnegative term\par
$\B_{\mathrm{disj}}\geq0$
\end{minipage}
\caption{The three contributions in the Bochner expansion.}
\label{fig:lb-interactions}
\end{figure}

Writing $\nabla_\tau\psi(x)=\psi(\tau x)-\psi(x)$, let
\begin{equation}\label{eq:lb-F}
 \begin{split}
 F_{\tau,\nu}(x)
 ={}&\widehat\rho(x,\tau x)
     \nabla_\tau\psi(x)\nabla_\nu\psi(x)\\
 &+\frac12\widehat\rho_1(x,\tau x)
       \bigl(\nabla_\tau\psi(x)\bigr)^2\nabla_\nu\rho(x).
 \end{split}
\end{equation}
Expanding~\eqref{eq:bochner-forms} and using reversibility gives a
sum over ordered pairs $(\tau,\nu)$. The two transpositions are either
equal, overlapping in one symbol, or disjoint. Denote the corresponding
unnormalized sums by $\B_{\mathrm{diag}}$, $\B_{\mathrm{ov}}$ and
$\B_{\mathrm{disj}}$. Then
\begin{equation}\label{eq:lb-three-way}
 \begin{split}
 n!d^2\mcB(\rho,\psi)
 &=\sum_{x\in \mc{S}_n}\sum_{\tau,\nu\in T_n}F_{\tau,\nu}(x)\\
 &=\B_{\mathrm{diag}}+\B_{\mathrm{ov}}+\B_{\mathrm{disj}}.
 \end{split}
\end{equation}
Figure~\ref{fig:lb-interactions} gives the resulting classification.
We keep the full diagonal coefficient, group overlapping pairs into
six-state blocks, and discard the nonnegative contribution of disjoint
pairs. The vertices in this first picture are the symbols moved by the
transpositions.

\suppressfloats[t]

To handle the disjoint pairs, use the representation of
Section~\ref{sec:block-decomposition} with $G=T_n$, $c(x,\tau)=d^{-1}$ and
\begin{equation}\label{eq:lb-R}
 R(x,\tau,\nu)=
 \begin{cases}
 d^{-2},&\operatorname{supp}\tau\cap\operatorname{supp}\nu=\varnothing,\\
 0,&\text{otherwise}.
 \end{cases}
\end{equation}
This function satisfies Assumption~\ref{assum:R}: it is symmetric in the
moves, invariant under each transposition, and supported on commuting
pairs. Thus $\Gamma=d^{-2}-R$ retains exactly the equal and overlapping
pairs. Proposition~\ref{prop:block-bochner} gives
$\B_{\mathrm{disj}}\ge n!d^2\tildeB_3\ge0$, and hence
\begin{equation}\label{eq:lb-reduced-bochner}
 n!d^2\mcB(\rho,\psi)
 \ge \B_{\mathrm{diag}}+\B_{\mathrm{ov}}.
\end{equation}
To estimate $\B_{\mathrm{ov}}$, we group its terms into six-state
blocks.

We now pass from the moved symbols to the permutation states.
If $\tau$ and $\nu$ share one symbol, their supports have union $I$
of cardinality three. Their conjugate $\tau\nu\tau$ is the third
transposition supported on $I$, so they generate
\[
 S_I=\{\sigma\in \mc{S}_n:\sigma(j)=j\text{ for }j\notin I\}\cong S_3.
\]
Starting from $x$, repeated applications of these moves reach exactly
the six states in the right coset $S_Ix$.

The block graph uses all three transpositions supported on $I$.
Its vertices split into two classes of three, according to their
parity. Each state has three distinct transposition neighbors in the
opposite class, and is therefore adjacent to every state in that class.
Thus the block graph is $K_{3,3}$.
Let $\mathcal K_n$ be the family of all these blocks, taking each right
coset once for each three-element set $I$.

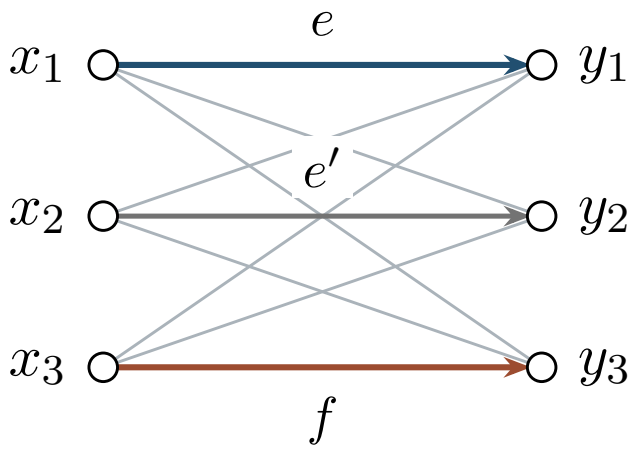
Figure~\ref{fig:lb-block} also marks a perfect matching: three pairwise
disjoint edges covering all six states. Any target edge $e$ can be
completed to such a matching $\{e,e',f\}$.
Any two matching edges are opposite edges of a square.
The local proof will select these squares, and other squares through
$f$, to control the gradient on $e$.

\suppressfloats[t]
\begin{figure}[!htbp]
\centering
\begin{minipage}[c]{.46\textwidth}
\centering
\begin{tikzpicture}[x=1cm,y=1cm]
 \foreach \i/\yy in {1/2.0,2/1.0,3/0.0}{
   \coordinate (x\i) at (0,\yy);
   \coordinate (y\i) at (2.9,\yy);
 }
 \foreach \i in {1,2,3}{\foreach \j in {1,2,3}{
   \draw[lb edge] (x\i)--(y\j);
 }}
 \draw[lb strong,lb arrow] (x1)--node[lb label,above=3pt]{$e$}(y1);
 \draw[draw=black!55,line width=.95pt,lb arrow] (x2)--node[lb label,above=3pt]{$e'$}(y2);
 \draw[lb deficit,lb arrow] (x3)--node[lb label,below=3pt]{$f$}(y3);
 \foreach \i in {1,2,3}{
   \node[lb vertex,label=left:$x_\i$] at (x\i){};
   \node[lb vertex,label=right:$y_\i$] at (y\i){};
 }
\end{tikzpicture}
\end{minipage}\hfill
\begin{minipage}[c]{.49\textwidth}
\small
For $I=\{i,j,k\}$, one possible labeling is
\[
 \begin{array}{ll}
 x_1=x,& y_1=(ij)x,\\[2pt]
 x_2=(ijk)x,& y_2=(jk)x,\\[2pt]
 x_3=(ikj)x,& y_3=(ik)x.
 \end{array}
\]
Every left vertex is joined to every right vertex.
The marked edges form a perfect matching containing the target edge $e$.
Any two matching edges are opposite edges of a square.
\end{minipage}
\caption{The six permutation states of a block $S_Ix\cong K_{3,3}$.}
\label{fig:lb-block}
\end{figure}

To group the overlapping terms within a block, it is convenient
to collect the two orders of each pair of moves.
An \emph{angle} is an unordered pair of distinct edges with a common
vertex, denoted by $\alpha=(x;\{y,z\})$. Put
\[
 r=\rho(x),\quad s=\rho(y),\quad t=\rho(z),
 \qquad u=\psi(y)-\psi(x),\quad v=\psi(z)-\psi(x).
\]
The sum of the two ordered contributions at this angle is
\begin{equation}\label{eq:lb-angle}
 C_\alpha=
 \frac12(t-r)\theta_1(r,s)u^2
 +\frac12(s-r)\theta_1(r,t)v^2
 +\bigl[\theta(r,s)+\theta(r,t)\bigr]uv.
\end{equation}
Indeed, $C_\alpha=F_{\tau,\nu}(x)+F_{\nu,\tau}(x)$ when
$y=\tau x$ and $z=\nu x$.
For a block $B$ and a subgraph $H\subseteq B$, write
\[
 \B_{\mathrm{ov}}^H=\sum_{\alpha\subset H}C_\alpha.
\]
The superscript specifies the subgraph on which the contribution is
taken. Within a six-state block, any two distinct transpositions
overlap, so its off-diagonal contribution is precisely
$\B_{\mathrm{ov}}^B$. These quantities carry no global normalization
factors.

Each overlapping angle determines a unique set $I$ and a unique coset
$S_Ix$. Thus the overlapping contribution is exactly
\begin{equation}\label{eq:lb-block-sum}
 \B_{\mathrm{ov}}
 =\sum_{B\in\mathcal K_n}\B_{\mathrm{ov}}^B.
\end{equation}
Consequently,~\eqref{eq:lb-reduced-bochner} reads
\begin{equation}\label{eq:lb-block-reduction}
 \mcB(\rho,\psi)
 \ge\frac{\B_{\mathrm{diag}}+\B_{\mathrm{ov}}}{n!d^2}
 =\frac1{n!d^2}
   \left[\B_{\mathrm{diag}}+
         \sum_{B\in\mathcal K_n}\B_{\mathrm{ov}}^B\right].
\end{equation}

For an unoriented edge $e=\{x,y\}$, define
\begin{equation}\label{eq:lb-edge-data}
 w_e=\theta\bigl(\rho(x),\rho(y)\bigr),\qquad
 g_e=\psi(y)-\psi(x),\qquad
 \ell_e=\bigl|\log\rho(y)-\log\rho(x)\bigr|.
\end{equation}
An orientation is chosen whenever the sign of $g_e$ matters. The
quantities $w_e$, $\ell_e$ and $g_e^2$ are independent of this choice.
If $E_n$ is the set of unoriented transposition edges, then
\begin{equation}\label{eq:lb-action}
 \A(\rho,\psi)=\frac1{n!d}\sum_{e\in E_n}w_eg_e^2.
\end{equation}

We now compute the first coefficient in~\eqref{eq:lb-strategy}.
The repeated-transposition terms already give a positive curvature bound.
Keeping their full dependence on the density will allow them to
compensate for the loss in the local block estimate at large contrasts.

\begin{lemma}[Exact diagonal contribution]\label{lem:lb-diagonal}
With the convention $\sinh\ell/\ell=1$ at $\ell=0$,
\begin{equation}\label{eq:lb-diagonal}
 \B_{\mathrm{diag}}=
 \sum_{e\in E_n}w_eg_e^2
 \left(1+\frac{\sinh\ell_e}{\ell_e}\right).
\end{equation}
\end{lemma}

\begin{proof}
Let $e=\{x,\tau x\}$, $r=\rho(x)$ and $s=\rho(\tau x)$.
The two endpoint contributions give
\[
 F_{\tau,\tau}(x)+F_{\tau,\tau}(\tau x)
 =g_e^2\left[2\theta(r,s)
        +\frac{s-r}{2}\bigl(\theta_1(r,s)-\theta_2(r,s)\bigr)\right].
\]
Using
\[
 r\theta_1(r,s)+s\theta_2(r,s)=\theta(r,s),
 \qquad
 \theta_1(r,s)+\theta_2(r,s)=\frac{\theta(r,s)^2}{rs},
\]
the bracket is
\[
 \theta(r,s)\left(1+\frac{(r+s)\theta(r,s)}{2rs}\right)
 =\theta(r,s)\left(1+
       \frac{\sinh|\log(s/r)|}{|\log(s/r)|}\right).
\]
Continuity handles $r=s$, and summing over $E_n$ proves the identity.
\end{proof}

Replacing $1+\sinh\ell/\ell$ by its minimum $2$ and using only the
nonnegativity of the block terms recovers the bound
$\kappa_n\ge2/d=4/[n(n-1)]$ from~\cite{EMT2015}.
The improvement uses the growth of the exact coefficient: it compensates
for the deterioration of the local block estimate when $\ell$ is large.
It remains to bound $\B_{\mathrm{ov}}$. By~\eqref{eq:lb-block-sum},
we can do this by estimating $\B_{\mathrm{ov}}^B$ on one block at a time.

\FloatBarrier
\subsection{The six-state estimate}\label{subsec:lb-six-state}

The following local inequality is the estimate we need for
$\B_{\mathrm{ov}}$. It retains the difference on each edge so that it
can later be combined with the exact diagonal.

\begin{prop}\label{prop:lb-six-state} (Six-state lemma)
For every block $B\cong K_{3,3}$, every $\rho>0$ and every $\psi$ on $B$,
\begin{equation}\label{eq:lb-six-state}
 \B_{\mathrm{ov}}^B\ge c_0
 \sum_{e\in E(B)}\frac{w_eg_e^2}{1+\ell_e},
 \qquad c_0=\frac1{10368}.
\end{equation}
Here $E(B)$ consists of the nine unoriented edges.
\end{prop}

Bounded edge differences give a positive fraction of the block energy.
The estimate itself holds for every positive density, with each edge
retaining its own difference. For the proof we use the square identity of Erbar, Maas and the third
author~\cite[Lemma~3.4]{EMT2015}, together with the quantitative
concavity estimate proved below.


A single square provides two kinds
of nonnegative terms: a squared alternating increment of $\psi$, and
squared edge gradients weighted by concavity deficits of $\theta$.
The local proof will use both kinds of
terms, selecting them from several squares in the same block.

The logarithmic mean is concave and homogeneous of degree one. Hence
its tangent-plane deficit
\begin{equation}\label{eq:lb-deficit}
 D(r,s;u,v):=u\theta_1(r,s)+v\theta_2(r,s)-\theta(u,v)
\end{equation}
is nonnegative for $r,s,u,v>0$. The order of the arguments records
which density is paired with which derivative.
For a square $Q=(z_1,z_2,z_3,z_4,z_1)\subset B$, with indices read
modulo four, set
\[
 r_i=\rho(z_i),\qquad
 g_i=\psi(z_{i+1})-\psi(z_i),\qquad
 w_i=\theta(r_i,r_{i+1}),
\]
and let $T_Q=\psi(z_1)-\psi(z_2)+\psi(z_3)-\psi(z_4)$.
The cited identity, with global normalization factors removed, reads
\begin{equation}\label{eq:lb-square}
 2\B_{\mathrm{ov}}^Q
 =T_Q^2\sum_{i=1}^4w_i
   +\sum_{i=1}^4g_i^2D(r_i,r_{i+1};r_{i-1},r_{i+2})
 \ge0.
\end{equation}

For constant density, all deficits vanish, leaving only the squared
alternating increment. A single square can therefore contribute zero for
a nonconstant potential; see~\cite[Remark~3.5]{EMT2015}.
The six-state estimate will use how the different squares constrain one another.

A block $B\cong K_{3,3}$ has $\binom32^2=9$ squares and
$6\binom32=18$ angles. Each angle is contained in exactly two squares:
the two neighbors are fixed, and there are two choices for the fourth
vertex. Consequently,
\begin{equation}\label{eq:lb-nine-squares}
 \sum_{Q\subset B}2\B_{\mathrm{ov}}^Q
 =4\B_{\mathrm{ov}}^B.
\end{equation}
Thus selected nonnegative terms from the square identities give
a lower bound on $4\B_{\mathrm{ov}}^B$. We will use a matching
containing the target edge. If its companion weights are large enough,
the alternating increments control the target gradient. If one weight
is small, the next lemma provides the needed concavity deficit.


Suppose the target edge has endpoint densities $(a,b)$ and a
companion matching edge has densities $(c,d)$. If the companion
weight $\theta(c,d)$ is small relative to $\theta(a,b)$, the following
lemma forces a quantitative gap in the concavity inequality.
The three subtracted means correspond to the crossed density pairs
that will appear in Figure~\ref{fig:lb-four-squares}.
This is where the factor $(1+|\log(a/b)|)^{-1}$ enters the local bound.

\begin{lemma}\label{lem:lb-mean}(Quantitative concavity of the logarithmic mean)
Let $a,b,c,d>0$ and suppose that
$\theta(c,d)\le\theta(a,b)/4$. Then
\begin{equation}\label{eq:lb-mean-gap}
 \theta(a+2c,b+2d)-\theta(a,d)-\theta(c,b)-\theta(c,d)
 \ge\frac{\theta(a,b)}{144\bigl(1+|\log(a/b)|\bigr)}.
\end{equation}
\end{lemma}

\begin{proof}
Set
\[
 U=a+2c,\qquad V=b+2d,\qquad
 p=\frac{(a,c,c)}{U},\qquad q=\frac{(d,b,d)}{V}.
\]
The vectors $p$ and $q$ are probability vectors. The hypothesis forces
$a\ge4c$ or $b\ge4d$: otherwise monotonicity and homogeneity would give
$\theta(a,b)<4\theta(c,d)$. If $a\ge4c$, then
$p_1\ge2/3$ whereas $q_1<1/2$. If $b\ge4d$, then
$q_2\ge2/3$ whereas $p_2<1/2$. Thus, in either case,
\[
 \frac12\sum_{i=1}^3|p_i-q_i|\ge\frac16.
\]
Writing $\Delta^2=\sum_i(\sqrt{p_i}-\sqrt{q_i})^2$,
Cauchy--Schwarz gives
\[
 \frac12\sum_i|p_i-q_i|
 \le\frac\Delta2
       \left(\sum_i(\sqrt{p_i}+\sqrt{q_i})^2\right)^{1/2}
 \le\Delta.
\]
In particular, $\Delta^2\ge1/36$.

For $0\le t\le1/2$, the weighted arithmetic--geometric mean inequality
gives
\[
 p_i^tq_i^{1-t}
 =(\sqrt{p_iq_i})^{2t}q_i^{1-2t}
 \le2t\sqrt{p_iq_i}+(1-2t)q_i.
\]
Summing, and interchanging $p,q$ when $t\ge1/2$, we obtain
\begin{equation}\label{eq:lb-affinity}
 1-\sum_ip_i^tq_i^{1-t}\ge\min\{t,1-t\}\Delta^2.
\end{equation}
The integral representation of the logarithmic mean now yields
\begin{align*}
 \theta(U,V)-\sum_i\theta(Up_i,Vq_i)
 &=\int_0^1 U^tV^{1-t}
       \left(1-\sum_ip_i^tq_i^{1-t}\right)\,dt\\
 &\ge\frac1{36}\int_0^1\min\{t,1-t\}a^tb^{1-t}\,dt,
\end{align*}
where we used $U\ge a$ and $V\ge b$. For
$\ell=|\log(a/b)|$, direct integration gives
\begin{equation}\label{eq:lb-integral-ratio}
 \frac{\displaystyle\int_0^1\min\{t,1-t\}a^tb^{1-t}\,dt}
      {\theta(a,b)}
 =\frac{\tanh(\ell/4)}{\ell}
 \ge\frac1{4+\ell}
 \ge\frac1{4(1+\ell)}.
\end{equation}
The ratio at $\ell=0$ is $1/4$. For $\ell>0$, the first inequality
follows from $\tanh u\ge u/(1+u)$, which is equivalent to
$e^{2u}\ge1+2u$. Finally, the three pairs $(Up_i,Vq_i)$ are
$(a,d)$, $(c,b)$ and $(c,d)$. Combining the last two displays proves
\eqref{eq:lb-mean-gap}.
\end{proof}

The factor $(1+|\log(a/b)|)^{-1}$ comes from the last integral:
the geometric means can concentrate near an endpoint of $[0,1]$ as
the log-density difference grows. Estimate~\eqref{eq:lb-affinity} quantifies
the separation of the two probability vectors before integration.

\begin{proof}[Proof of Proposition~\ref{prop:lb-six-state}]
Orient every edge from the left part of $B$ to the right part, as in
Figure~\ref{fig:lb-block}. For each fixed target edge $e$, we prove
\begin{equation}\label{eq:lb-one-edge}
 4\B_{\mathrm{ov}}^B
 \ge\frac{w_eg_e^2}{288(1+\ell_e)}.
\end{equation}
Complete $e$ to a perfect matching $\{e,e',f\}$.
Each pair of matching edges determines a square. With the common
left-to-right orientation, its alternating increment is the sum
of their gradients, up to sign.

\smallskip
\noindent\emph{Case 1: both  weights satisfy
$w_{e'},w_f\ge w_e/4$.}
Here the alternating increments alone control the target gradient.
The three pairs of matching edges give three distinct squares.
In each, retain the first term of~\eqref{eq:lb-square}; its coefficient
is at least $w_e/4$. Hence
\begin{equation}\label{eq:lb-case-one}
 \begin{split}
 4\B_{\mathrm{ov}}^B&\ge\frac{w_e}{4}
 \bigl[(g_e+g_{e'})^2+(g_e+g_f)^2+(g_{e'}+g_f)^2\bigr]\\
 &\ge\frac{w_e}{3}g_e^2.
 \end{split}
\end{equation}
The last inequality follows from Cauchy--Schwarz and
\[
 2g_e=(g_e+g_{e'})+(g_e+g_f)-(g_{e'}+g_f).
\]
Thus the three alternating increments cannot all be small while
$g_e$ is large. Since $\ell_e\ge0$, this proves
\eqref{eq:lb-one-edge} in the first case.

\smallskip
\noindent\emph{Case 2: one  weight is smaller than $w_e/4$.}
The alternating-increment terms need not suffice on their own.
We will control $g_e+g_f$ with one square and use three density
deficits to control $g_f$. Together, these control $g_e$.
Relabel the two companion edges so that $w_{e'}<w_e/4$, and write
\[
 \begin{array}{c|ccc}
 \text{edge}&e=(x_1,y_1)&e'=(x_2,y_2)&f=(x_3,y_3)\\[2pt]
 \text{endpoint densities}&(a,b)&(c,d)&(r,s).
 \end{array}
\]
Consider the four distinct squares through $f$,
\[
 Q_{ij}=(x_3,y_3,x_i,y_j,x_3),\qquad i,j\in\{1,2\}.
\]
Figure~\ref{fig:lb-four-squares} shows the terms retained from them.

\begin{figure}[!htbp]
\centering
\newcommand{\lbpanel}[4]{%
\begin{minipage}{.47\textwidth}
\centering
{\small
\ifnum#1=1\ifnum#2=1
 Control of $g_e+g_f$
\else
 Deficit at $f$
\fi\else
 Deficit at $f$
\fi}\par
\textit{$Q_{#1#2}$}\par\smallskip
\begin{tikzpicture}[x=1cm,y=.82cm]
 \foreach \i/\yy in {1/2,2/1,3/0}{
   \coordinate (x\i) at (0,\yy);
   \coordinate (y\i) at (2.65,\yy);
 }
 \foreach \i in {1,2,3}{\foreach \j in {1,2,3}{
   \draw[draw=black!12,line width=.4pt] (x\i)--(y\j);
 }}
 \draw[#3] (x3)--(y#2)--(x#1)--(y3)--cycle;
 \draw[#3,lb arrow] (x3)--node[lb label,below=2pt]{$f$}(y3);
 \ifnum#1=1\ifnum#2=1
  \draw[lb strong,lb arrow] (x1)--node[lb label,above=2pt]{$e$}(y1);
 \fi\fi
 \ifnum#1=2\ifnum#2=2
  \node[lb label,above=2pt] at (1.325,1) {$e'$};
 \fi\fi
 \foreach \i/\rr/\ss in {1/a/b,2/c/d,3/r/s}{
   \node[lb vertex,label={[font=\scriptsize]left:{$x_\i\;(\rr)$}}] at (x\i){};
   \node[lb vertex,label={[font=\scriptsize]right:{$y_\i\;(\ss)$}}] at (y\i){};
 }
\end{tikzpicture}\par\smallskip
{\small $#4$}
\end{minipage}}
\lbpanel{1}{1}{lb strong}{w_e(g_e+g_f)^2}\hfill
\lbpanel{1}{2}{lb deficit}{g_f^2D(r,s;d,a)}
\par\medskip
\lbpanel{2}{1}{lb deficit}{g_f^2D(r,s;b,c)}\hfill
\lbpanel{2}{2}{lb deficit}{g_f^2D(r,s;d,c)}
\caption{The four squares used in Case~2.
The first controls $g_e+g_f$, while the
other three provide concavity deficits at $f$.}
\label{fig:lb-four-squares}
\end{figure}
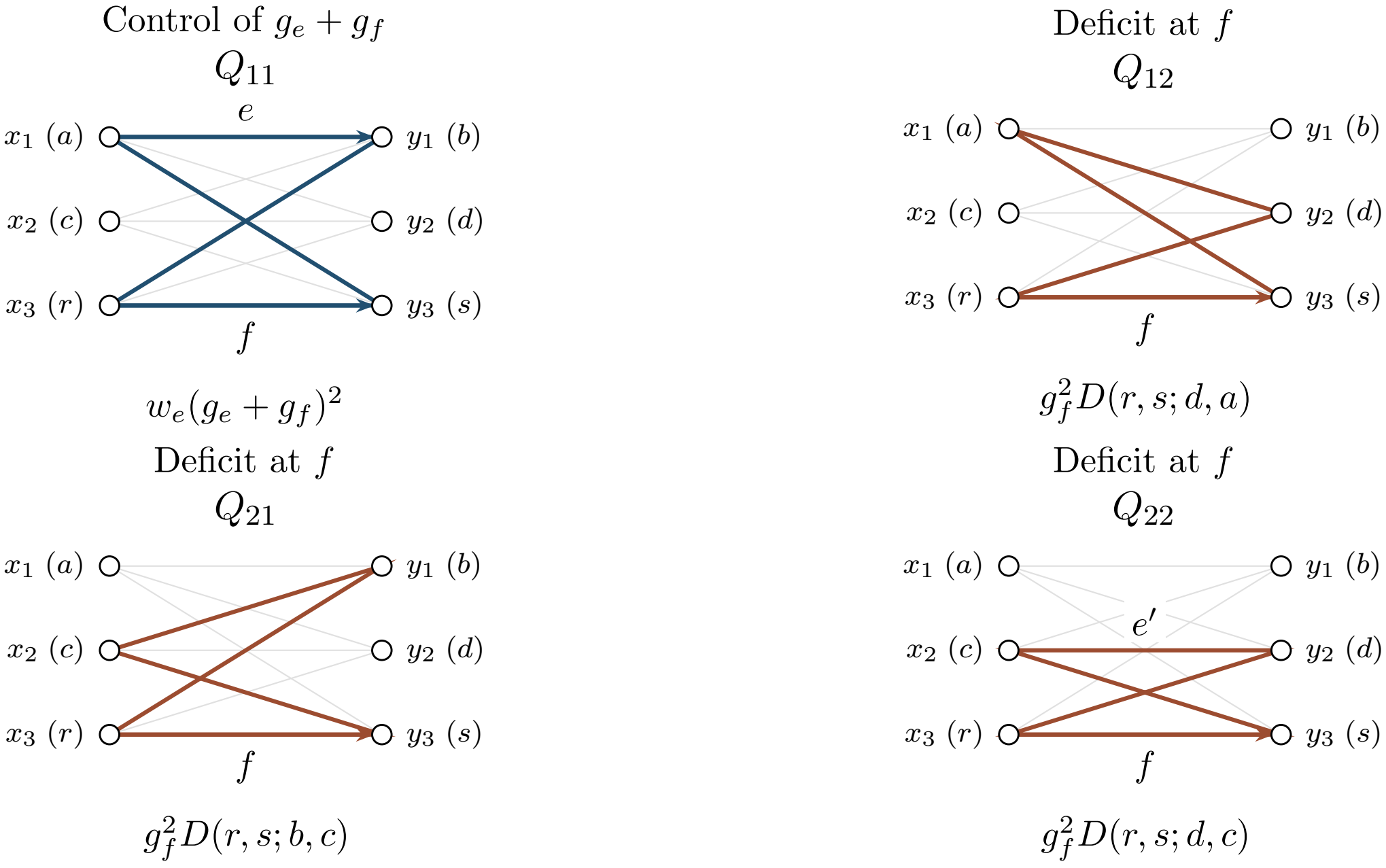

From $Q_{11}$ retain the alternating-increment term, whose coefficient
is at least $w_e$. From each of the other three squares retain the
deficit term attached to $f$. This gives
\begin{equation}\label{eq:lb-case-two}
 \begin{split}
 4\B_{\mathrm{ov}}^B&\ge w_e(g_e+g_f)^2+g_f^2\Xi,\\
 \Xi&=D(r,s;d,a)+D(r,s;b,c)+D(r,s;d,c).
 \end{split}
\end{equation}
The order of the densities is fixed by the geometry: in $Q_{ij}$ the
other neighbor of $x_3$ is $y_j$, and the other neighbor of $y_3$ is
$x_i$. Thus the deficit at $f$ is
$D(r,s;\rho(y_j),\rho(x_i))$.

By~\eqref{eq:lb-deficit} and symmetry of $\theta$,
\begin{align*}
 \Xi
 &=(b+2d)\theta_1(r,s)+(a+2c)\theta_2(r,s)
      -\theta(a,d)-\theta(c,b)-\theta(c,d)\\
 &\ge\theta(a+2c,b+2d)-\theta(a,d)-\theta(c,b)-\theta(c,d).
\end{align*}
The small-weight assumption says $\theta(c,d)<\theta(a,b)/4$.
Lemma~\ref{lem:lb-mean} therefore gives
\[
 \Xi\ge\frac{w_e}{144(1+\ell_e)}.
\]
If $g_e+g_f$ is small, the deficits control the gradient $g_f$
that cancels $g_e$. More precisely,~\eqref{eq:lb-case-two} gives
\[
 4\B_{\mathrm{ov}}^B
 \ge\frac{w_e}{144(1+\ell_e)}
       \bigl[(g_e+g_f)^2+g_f^2\bigr]
 \ge\frac{w_eg_e^2}{288(1+\ell_e)}.
\]
This proves~\eqref{eq:lb-one-edge} in both cases.

Finally, summing over the nine target edges gives
\[
 36\B_{\mathrm{ov}}^B
 \ge\frac1{288}\sum_{e\in E(B)}
          \frac{w_eg_e^2}{1+\ell_e}.
\]
Since $36\cdot288=10368$, the proposition follows.
\end{proof}

\FloatBarrier
\subsection{Summing the blocks}
\label{subsec:lb-global}

We now use the local estimate to bound the original overlapping
contribution $\B_{\mathrm{ov}}$, and then add $\B_{\mathrm{diag}}$.

\begin{proof}[Proof of Theorem~\ref{thm:lower-bound}]
Fix an edge $e=\{x,(ij)x\}$. A block $S_Ix$ contains $e$ exactly when
$I=\{i,j,k\}$ for some $k\notin\{i,j\}$. For each such $I$ there is
exactly one coset containing $x$. Thus each edge belongs to $n-2$
blocks. Using~\eqref{eq:lb-block-sum} and
Proposition~\ref{prop:lb-six-state}, we obtain
\begin{equation}\label{eq:lb-multiplicity}
 \begin{split}
 \B_{\mathrm{ov}}
 &=\sum_{B\in\mathcal K_n}\B_{\mathrm{ov}}^B\\
 &\ge c_0\sum_{B\in\mathcal K_n}\sum_{e\in E(B)}
                 \frac{w_eg_e^2}{1+\ell_e}\\
 &=c_0(n-2)\sum_{e\in E_n}\frac{w_eg_e^2}{1+\ell_e}.
 \end{split}
\end{equation}
Adding the exact diagonal from Lemma~\ref{lem:lb-diagonal} in
\eqref{eq:lb-block-reduction} now gives
\begin{equation}\label{eq:lb-profile-bound}
 \begin{split}
 \mcB(\rho,\psi)
 &\ge\frac{\B_{\mathrm{diag}}+\B_{\mathrm{ov}}}{n!d^2}\\
 &\ge\frac1{n!d^2}
       \sum_{e\in E_n}w_eg_e^2\Phi_n(\ell_e),
 \end{split}
\end{equation}
where $\Phi_n$ is the profile in~\eqref{eq:lb-strategy}.
By~\eqref{eq:lb-action}, when $\A(\rho,\psi)>0$, the quotient
$\mcB(\rho,\psi)/\A(\rho,\psi)$ is bounded below by $1/d$ times
the average of $\Phi_n(\ell_e)$ with weights $w_eg_e^2$.
It is therefore enough to bound $\Phi_n$ uniformly from below.
The difference is still present in both contributions, so they can
now compensate for one another.

For $n\ge 3$, if $0\le t\le\log(n-1)$, then
\[
\Phi_n(t)
\ge 1+\frac{c_0(n-2)}{1+\log(n-1)}
\ge \frac{c_0(n-1)}{1+\log(n-1)}.
\]
If $t>\log(n-1)$, the monotonicity of
$\sinh t/t$ and
$\sinh(\log(n-1))\ge(n-2)/2$ give
\[
\Phi_n(t)
\ge 1+\frac{n-2}{2\log(n-1)}
\ge \frac{n-1}{2(1+\log(n-1))}
\ge \frac{c_0(n-1)}{1+\log(n-1)}.
\]
For $n=2$, $\Phi_2(t)\ge 2$, so the same
lower bound holds. Consequently, by~\eqref{eq:lb-action} and $d=\binom n2$,
\[
  \mcB(\rho,\psi)\ge
  \frac{2c_0}{n(1+\log(n-1))}\,\A(\rho,\psi).
\]
Since $1+\log(n-1)\le 2\log n$ for $n\ge2$,
the curvature criterion~\eqref{eq:bochner-criterion}
gives~\eqref{eq:lb-main}
\end{proof}

The cutoff at $\log(n-1)$ separates two regimes in the proof,
without restricting the density. On every edge, either the $n-2$
block contributions give the required gain or the exact diagonal
does. 

The same local argument yields a lower curvature bound for a broader class of finite groups.

\begin{corollary}[Three-transposition systems]\label{cor:three-transposition}
Let $G$ be a finite nontrivial group generated by a set
$T\subset G\setminus\{1_G\}$ satisfying:
\begin{enumerate}
 \item $s^2=1_G$ for every $s\in T$;
 \item $gTg^{-1}=T$ for every $g\in G$;
 \item any two distinct elements of $T$ either commute or
 generate a subgroup isomorphic to $S_3$.
\end{enumerate}
Equip $G$ with its uniform probability measure and the generator
\[
 \L f(x)=\frac1d\sum_{s\in T}\bigl(f(sx)-f(x)\bigr),
 \qquad d=|T|.
\]
Set
\[
 b_s=\frac12\#\{t\in T:st\ne ts\},
 \qquad b=\min_{s\in T}b_s.
\]
Then
\begin{equation}\label{eq:three-transposition-bound}
 \kappa_{\mathrm{ent}}(G,T)
 \geq \frac{c_0(1+b)}{d\bigl(1+\log(1+b)\bigr)},
 \qquad c_0=\frac1{10368}.
\end{equation}
\end{corollary}

Indeed, commuting pairs contribute nonnegatively, while each noncommuting
pair generates a six-state block. Conjugation invariance ensures that all
three involutions of this copy of $S_3$ belong to $T$, and an edge of type
$s$ lies in exactly $b_s$ distinct blocks: each such subgroup contains
exactly two other involutions. Thus the profile in
\eqref{eq:lb-strategy} is replaced by
\[
 1+\frac{\sinh t}{t}+\frac{c_0b}{1+t},
\]
and the same scalar comparison proves~\eqref{eq:three-transposition-bound}. The argument therefore applies whenever pairs of distinct generators
produce commuting squares or copies of $S_3$ with Cayley graph $K_{3,3}$. In the case of the symmetric group $\mc{S}_n$, with $T$ consisting of all transpositions, we have $d=\binom{n}{2}$ and $b=n-2$,
recovering Theorem~\ref{thm:lower-bound}.

\section{Upper bound}\label{sec:upper-bound}
We now turn to the matching upper bound, which completes the proof of Theorem \ref{thm:main} and determines the sharp asymptotic order of $\kappa_n$. Our argument relies on a suitable choice of test functions and a concentration inequality for the Ewens distribution.

\begin{thm}[Upper bound] \label{thm:upper-bound}
There exists some universal constant $C > 0$ such that 
\[
	\kappa_n \leq \frac{C}{n \log n}.
\]
\end{thm}

To derive this upper bound, we introduce exponential tilts. For $\lambda \in \R$ and a non-constant function $\rho : \mc{S}_n \to \R$, define the exponentially tilted density density
\[
    \tilt(x)
     = 
     \frac{ 
        e^{-\lambda \rho(x)}
    }{ 
        \pi \bparen{ e^{-\lambda \rho } } 
    },
\]
and write 
\[
	\tiltL(x)
    = \frac{ \L \tilt(x) }{ \tilt(x) }.
\]
We note that $\tiltL$ is explicitly given by the formula,
\[
    \tiltL(x)
    = \sum_{y \in \mcX} \bparen{ \frac{ \nabla \tilt(x, y) }{ \tilt(x) } }Q(x, y)
    = \sum_{y \in \mcX} \bparen{ \frac{ \tilt(y) }{ \tilt(x) } - 1 }Q(x, y)
    = \sum_{y \in \mcX} \bparen{ e^{-\lambda \nabla \rho(x, y)} - 1 } Q(x, y).
\]
To simplify the notation, we will write $\tiltM := \tilt \pi$ and for functions $f, g: \mc{S}_n \to \R$, 
\[
    \<f, g \>_{\lambda} := \< f, g \>_{\tiltM} = \pi \bparen{ \tilt f g }.
\]
We similarly write $\var_{\lambda}(f) = \var_{\tiltM}(f)$ and $\cov_{\lambda}(f, g) = \cov_{\tiltM}(f, g)$.

In choosing the correct function to deduce the upper bound, given a density $\rho$, the choice $\psi = \log \rho$ is natural as this corresponds to the heat flow, i.e., the $\mc{W}$-gradient flow with respect to entropy. With this choice, the introduction of the tilt density $\tilt$ and the corresponding $\tiltL$ can be motivated by the following computations. For any $\rho \in \mc{P}_*(\mcX)$, 
\begin{align*}
    \mc{A}(\rho, \log \rho)
    &= \< \widehat{\rho} \, \nabla \log \rho, \nabla \log \rho \>_{\pi}
    = \< \nabla \rho, \nabla \log \rho \>_{\pi}
    \\&= - \< \rho, \L \log \rho \>_{\pi}
    = - \< \L \rho, \log \rho \>_{\pi}
    = - \< \frac{\L \rho}{\rho}, \rho \log \rho \>_{\pi}
    = - \< \frac{\L \rho}{\rho}, \log \rho \>_{\rho \pi}.
\end{align*}
Similarly, observe along the heat flow $\rho_t = e^{t \L} \rho$,
\[
    \frac{d}{dt} \bigg|_{t = 0} \widehat{\rho}_t = \widehat{\L \rho}
\]
and 
\[
    \frac{d}{dt} \bigg|_{t = 0} \rho_t = \L \rho, 
    \qquad 
    \frac{d}{dt} \bigg|_{t = 0} \log \rho_t = \frac{\L \rho}{\rho}.
\]
Therefore, using the identity $\widehat{\rho}_t \nabla \log \rho_t = \nabla \rho_t$, by the product rule,
\[
    \widehat{ \L \rho} \, \nabla \log \rho
    + 
    \widehat{\rho} \, \nabla \paren{ \frac{\L \rho}{\rho} }
    =
    \nabla \L \rho
\]
Plugging this into the definition of $\mc{B}$, we find
\begin{align*}
    \mc{B}(\rho, \log \rho) 
    &=
    \frac{1}{2} \< \widehat{ \L \rho} \, \nabla \log \rho, \nabla \log \rho \>_{\pi}
    -
    \< \widehat{\rho} \, \nabla \log \rho, \nabla \L \log \rho \>_{\pi}
    \\&=
    \frac{1}{2} \< \nabla \L \rho, \nabla \log \rho \>_{\pi}
    -
    \frac{1}{2} 
    \< 
        \widehat{\rho} \, \nabla \paren{ \frac{\L \rho}{\rho}}, 
        \nabla \log \rho 
    \>_{\pi}
    +
    \< \L \rho, \L \log \rho \>_{\pi}
    \\&=
    \frac{1}{2} \< \L \rho, \L \log \rho \>_{\pi}
    +
    \frac{1}{2}\< \frac{\L \rho}{\rho} , \L \rho \>_{\pi}
    =
    \frac{1}{2} \< \L \rho, \L \log \rho + \frac{\L \rho}{\rho} \>_{\pi}
\end{align*}
Applying these identities to $\rho_{\lambda}$, both  for $\mc{B}(\tilt, \log \tilt)$ and $\mc{A}(\tilt, \log \tilt)$ can be expressed in terms of $\tilt$ and $\tiltL$. Moreover, $\log \tilt$ is equal to $- \lambda \rho$ plus constant, i.e.,
\[
    \log \tilt = - \lambda \rho - \log \pi \bparen{ e^{- \lambda \rho} },
\]
and neither $\mc{B}$ nor $\mc{A}$ sees constants and both are homogeneous in the second coordinate. Therefore
\[
    \frac{\mc{B}( \tilt, \log \tilt)}{ \mc{A}(\tilt, \log \tilt)}
    =
    \frac{\mc{B}( \tilt, \rho)}{ \mc{A}(\tilt, \rho)}.
\]
Hence, the the tilt measure allows us to optimize over an appropriate choice $\rho$ and the the free variable $\lambda$. Indeed, we have the following result. 
\begin{prop} \label{prop:exponential-tilt}
We have, for any $\lambda > 0$,
\[
	\kappa_n 
	\leq
	\frac{ 
        \var_{\lambda}( \tiltL ) 
        - 
        \lambda \cov_{\lambda}(\tiltL, \L \rho) }
        { 
            2 \lambda 
            \< \rho_{\lambda}, \L \rho \>_{\pi} 
        }.
\]
In particular, if $\rho$ is such that $\nabla \rho(x, y) \in \{ -1, 1\}$ whenever $x \sim y$, then
\[
	\kappa_n 
    \leq 
    \frac{ 
        \sinh \lambda (\sinh \lambda + \lambda )
    }{ 
        2 \lambda \tanh(\lambda / 2) 
    } \var_{\lambda}(\L \rho ).
\]
\begin{proof}
From the computations in the preceding paragraph,
\[
    \mc{A}(\tilt, \log \tilt) 
    =  - \< \frac{\L \tilt}{\tilt}, \log \tilt \>_{\lambda}  
    = \lambda \< \tiltL, \rho \>_{\lambda}
    = \lambda \< \tilt, \L \rho \>_{\pi}
\]
and
\begin{align*}
    \mc{B}(\tilt, \log \tilt)
    = 
    \frac{1}{2} \< 
        \tiltL, 
        \L \log \tilt + \tiltL 
    \>_{ \lambda}
    =
    \frac{1}{2} \lpnormX{ \tiltL }{2}{\tiltM}^2 
    -
    \frac{\lambda}{2} \< \tiltL, \L \rho \>_{\lambda}. 
\end{align*}
Now, $\tiltL$ is mean zero with respect to the measure $\tiltM$ as
\[
    \pi \bparen{ \tilt \, \tiltL }
    =
    \pi \bparen{ \L \tilt } 
    =
    0
\]
by stationarity. We therefore find
\[
    2 \mc{B}(\tilt, \log \tilt) 
    = \var_{\lambda}(\tiltL) - \lambda \cov_{\lambda}(\tiltL, \L \rho).
\]
Dividing the above expression with the one we found for $\mc{A}(\tilt, \log \tilt)$ yields the first statement.

To see the second statement, let $\rho$ be as in the assumption, i.e., $\nabla \rho(x, y) \in \{-1, 1\}$ for all $x \sim y$. Observe that whenever $p \in \{ -1, 1\}$, 
\[
	e^{- \lambda p } = \cosh \lambda - p \sinh \lambda.
\]
We therefore find,
\begin{align*}
	\tiltL(x) 
	&= \sum_{y \in \mcX} \bparen{ e^{ -\lambda \nabla \rho(x, y)}  - 1 } Q(x, y)
	\\&= \sum_{y \in \mcX} 
        \bparen{ \cosh \lambda - \nabla \rho(x, y) \sinh \lambda - 1 } Q(x, y)
    = \cosh \lambda - \L \rho(x) \sinh \lambda - 1.
\end{align*}
Consequently, since $\tiltL$ is mean zero with respect to $\tiltM$,
\[
	0 
    = \pi \bparen{ \tilt \, \tiltL }  
    = \pi \bparen{ \tilt \paren{\cosh \lambda - \L \rho(x) \sinh \lambda - 1} }
    = \cosh \lambda - 1 - \pi \bparen{ \tilt\,\L \rho } \sinh \lambda.
\]
Rearranging yields
\[
	\pi \bparen{ \tilt\,\L \rho }
	=
	\frac{ \cosh \lambda - 1 }{ \sinh \lambda }
    = 
    \tanh(\lambda/2).
\]
Likewise, using that 
\[
    \tiltL(x) = - \sinh \lambda \bigl( \L \rho(x) - \tanh(\lambda / 2) \bigr),
\]
we find
\[
    \var_{\lambda}(\tiltL)
    =
    \var_{\lambda} \bigl( - \sinh \lambda \bigl( \L \rho - \tanh(\lambda / 2) \bigr) \bigr)
    =
    (\sinh \lambda)^2 \var_{\lambda}(\L \rho), 
\]
and
\[
    \cov_{\lambda}(\tiltL, \L \rho)
    =
    - \sinh \lambda \< \L \rho - \tanh(\lambda / 2), \L \rho \>_{\lambda}
    =
    - \sinh \lambda \var_{\lambda}(\L \rho).
\]
Putting everything together yields the identity,
\[
	\frac{ 
        \var_{\lambda}( \tiltL ) - \lambda \cov_{\lambda}(\tiltL, \L \rho) 
    }{ 
        2 \lambda \< \tilt, \L \rho \>_{\pi} 
    }
    =
	\frac{ 
        \sinh \lambda (\sinh \lambda + \lambda ) 
    }{ 
        2 \lambda  \tanh(\lambda / 2)
    } \var_{\lambda}(\L \rho ),
\]
which together with the first statement yields the second.
\end{proof}
\end{prop}

To derive the upper bound we need to find a suitable function $\rho$ and optimize over $\lambda$. A good candidate turns out to be 
\[
	\rho(x) = d - \mr{Cyc}(x)
\]
where $\mr{Cyc}(x)$ denotes the number of cycles of $x$, including fixed points. With this choice, the probability measure $\tiltM$ is the Ewens distribution with parameter $z = e^{\lambda}$. Using concentration of measure developed by Samson in \cite[Corollary~1.2(b), and (19) in its proof]{Samson2017} allows us then to derive the upper bound by bounding the variance of $\L \rho$ and optimizing over $\lambda$. We state this result mutatis mutandis.

\begin{prop}[Samson's inequality for Ewens measures] \label{prop:samson-ewens}
Let $z = e^{\lambda}$, $\lambda > 0$, and let $\tiltM$ be the Ewens probability
measure on $\mc{S}_n$ with parameter $z$, i.e.,
\[
    \tiltM(x)
    =
    \frac{ z^{\cyc(x)} }{ (z)_n},
\]
where $(z)_n = z (z + 1) \cdots (z + n - 1) $. Let $ f : \mc{S}_n \to \R$ and suppose for $1 \leq k \leq n$ there exist functions $\alpha_k: \mc{S}_n \to [0,\infty)$, such that
\[
    f(y) - f(x)
    \le
    \sum_{k=1}^n \alpha_k(y) \mb{1}_{\cparen{ y(k) \neq x(k) }}.
\]
Then, for every $t \geq 0$,
\[
    \tiltM \bigg[ \exp \! \paren{ -t \bigl(f(x) - \tiltM[f] \bigr) } \bigg]
    \leq
    \exp\! \paren{
        5t^2 \, \tiltM \bparen{ \, \sum_{k=1}^{n} \alpha_k^2(x) \, }
    }.
\]
In particular,
\[
    \var_{\tiltM}(f)
    \leq
    10 \, \tiltM \bparen{ \, \sum_{k=1}^{n} \alpha_k^2(x) \, }.
\]
\end{prop}

With these two preparatory results, i.e., \cref{prop:exponential-tilt} and \cref{prop:samson-ewens}, we can complete the argument.

\begin{proof}[Proof of \cref{thm:upper-bound}]
Let $\rho$ be as above,
\[
    \rho(x) = d - \cyc(x),
\]
with $\mu_{\lambda}$ denoting the resulting Ewens distribution. Let $\mc{C}(x)$ denote the cycles of $x$, and define
\[
    S(x) = \sum_{C \in \mc{C}(x)} \binom{\abs{C}}{2}.
\]
We also introduce $C_k \in \mc{C}(x)$, $1 \leq k \leq n$, to denote the unique cycle of $x$ containing $k$ and we let 
\[
    \alpha_k(x) = \binom{\abs{C_k(x)}}{2}.
\]
We verify that the assumptions in \cref{prop:exponential-tilt} and \cref{prop:samson-ewens} are met. First, a transposition either merges two cycles or splits one cycle into two; hence $\abs{ \cyc(\tau x) - \cyc(x)} = 1$, i.e., $\nabla \rho(x, y) \in \{ -1, 1\}$ whenever $x \sim y$. Secondly, $S$ counts exactly the transpositions whose two endpoints lie in the same cycle of $x$, i.e. the transpositions which split a cycle. Therefore,
\[
    \L \rho(x) = 1 - \frac{2S(x)}{d}
\]
and 
\begin{equation} \label{eq:var-L-rho}
    \var_{\lambda}(\L \rho) = \frac{4}{d^2} \var_{\lambda}(S).
\end{equation}
Thirdly, if $C \in \mc{C}(y) \setminus \mc{C}(x)$ for $x, y \in \mc{S}_n$, then there exists an index $k \in \{ 1, \ldots, n \}$ which lies in $C$ such that $y(k) \neq x(k)$. Consequently, since the cycles of $y$ are disjoint, by summing over the non-common cycles of $x$ and $y$, we find
\[
    S(y) - S(x) 
    \leq
    \sum_{C \in \mc{C}(y) \setminus \mc{C}(x)} \binom{\abs{C}}{2}
    =
    \sum_{k = 1}^n \binom{\abs{C_k(y)}}{2} \mb{1}_{ \cparen{ y(k) \neq x(k) } }
    =
    \sum_{k = 1}^n \alpha_k(y) \mb{1}_{ \cparen{ y(k) \neq x(k) } }
\]
Applying Samson's inequality for Ewens measures
(\cref{prop:samson-ewens}), we obtain
\[
    \var_{\lambda}(S) 
    \leq 
    10 \, \tiltM \bparen{ \, \sum_{k=1}^{n} \alpha_k^2(x) \, }
\]
and by \cref{prop:exponential-tilt} together with \eqref{eq:var-L-rho}
\begin{equation} \label{eq:intermediate-upper-bound}
    \kappa_n 
    \leq
    \frac{
        20 \sinh \lambda ( \sinh \lambda + \lambda)
    }{
        d^2 \lambda \tanh(\lambda / 2)
    }
    \tiltM \bparen{ \, \sum_{k=1}^{n} \alpha_k^2(x) \, }.
\end{equation}
It remains to bound the expectation under $\tiltM$ of the $\ell_2$ norm squared of $\alpha = (\alpha_k)_{k = 1}^n$ and optimize over $\lambda$. By symmetry,
\[
    \tiltM \bparen{ \, \sum_{k=1}^{n} \alpha_k^2(x) \, }
    =
    \tiltM \bparen{ \, \sum_{k=1}^{n} \binom{\abs{C_k(x)}}{2}^2 \, }
    =
    n \tiltM \bparen{ \, \binom{\abs{C_1(x)}}{2}^2 \, }.
\]
From now, we shall write $C := C_1$ and use the notation $(m)_{\underline{r}} = m(m - 1) \cdots (m - r + 1)$. Using the following standard Ewens cycle-length identity, see e.g., \cite[Exercise~3.1.1 and Theorem~3.2]{Pitman2006},
\[
    \tiltM \bparen{ \, \bigl( \abs{C} - 1 \bigr)_{\underline{r}}  \, }
    =
    \frac{r! (n-1)_{\underline{r}} }{ (e^{\lambda} + 1) \cdots (e^{\lambda} + r)}
    \leq
    r! \, n^r e^{ -r \lambda },
    \qquad 1 \leq r \leq 4,
\]
and that  
\[
    \binom{\abs{C}}{2}^{\!2}
    =
    \frac{\abs{C}^{2}(\abs{C}-1)^2}{4}
    =
    \frac14\Bigl(
        (\abs{C}-1)_{\underline{4}}
        +8(\abs{C}-1)_{\underline{3}}
        +14(\abs{C}-1)_{\underline{2}}
        +4(\abs{C}-1)_{\underline{1}}
    \Bigr),
\]
we find
\begin{equation} \label{eq:C1-binom-moment-bound}
\begin{aligned}
    \tiltM \bparen{ \, \binom{\abs{C}}{2}^{\!2} \, }
    \leq
    n e^{-\lambda}
    + 
    7 n^2 e^{ -2 \lambda }
    +
    12 n^3 e^{ -3 \lambda }
    +
    6 n^4 e^{ -4\lambda }.
\end{aligned}
\end{equation}
With the choice $\lambda = \log n$, by using the intermediate bound \eqref{eq:intermediate-upper-bound}, we then find
\[
    \kappa_n
    \leq 
    \frac{520}{n\log n}
    \left(\frac{n+1}{n-1}\right)^2
    \left(
        1-\frac1{n^2}+\frac{2\log n}{n}
    \right)
    =
    \frac{520+o(1)}{n\log n},
\]
as desired.

\end{proof}

\section*{AI disclosure}

We used artificial intelligence tools extensively over several months of
sustained, iterative work, with many successive questions, repeated proof
attempts and revisions aimed at obtaining the results and understanding
their proofs. AI tools also assisted with checks of arguments and
calculations, and with the exposition, figures and \LaTeX{} source.
In particular, the second author used AI tools to transcribe and
organize handwritten mathematical notes into \LaTeX{}.
The authors take responsibility for the mathematical content and its
presentation.

Eriksson's preprint~\cite{Eriksson2026}, posted on 10 December 2026,
also gives the order $(n\log n)^{-1}$ for the same normalized chain. As stated in the introduction, for transparency, we note that the two-sided estimate and its
proofs were already contained in a draft circulated among the
authors in September 2026. 


\begin{thebibliography}{99}

\bibitem{BE1985}
D. Bakry and M. \'Emery,
\emph{Diffusions hypercontractives},
in \emph{S\'eminaire de probabilit\'es XIX, 1983/84},
J. Az\'ema and M. Yor (eds.),
Lecture Notes in Math. \textbf{1123}, Springer, Berlin, 1985, 177--206.
\href{https://doi.org/10.1007/BFb0075847}{doi:10.1007/BFb0075847}.

\bibitem{BT2006}
S.~G. Bobkov and P. Tetali,
\emph{Modified logarithmic Sobolev inequalities in discrete settings},
J. Theoret. Probab. \textbf{19} (2006), no.~2, 289--336.
\href{https://doi.org/10.1007/s10959-006-0016-3}
{doi:10.1007/s10959-006-0016-3}.

\bibitem{Conforti2022}
G. Conforti,
\emph{A probabilistic approach to convex $(\phi)$-entropy decay for Markov chains},
Ann. Appl. Probab. \textbf{32} (2022), no.~2, 932--973.
\href{https://doi.org/10.1214/21-AAP1700}{doi:10.1214/21-AAP1700}.

\bibitem{CLP2020}
D.~Cushing, S.~Liu and N.~Peyerimhoff,
\emph{Bakry--\'Emery curvature functions on graphs},
Canad. J. Math. \textbf{72} (2020), no.~1, 89--143.
\href{https://doi.org/10.4153/CJM-2018-015-4}{doi:10.4153/CJM-2018-015-4}.

\bibitem{DS1981}
P. Diaconis and M. Shahshahani,
\emph{Generating a random permutation with random transpositions},
Z. Wahrscheinlichkeitstheorie verw. Gebiete \textbf{57} (1981), no.~2, 159--179.
\href{https://doi.org/10.1007/BF00535487}{doi:10.1007/BF00535487}.

\bibitem{DSC1996}
P. Diaconis and L. Saloff-Coste,
\emph{Logarithmic Sobolev inequalities for finite Markov chains},
Ann. Appl. Probab. \textbf{6} (1996), no.~3, 695--750.
\href{https://doi.org/10.1214/aoap/1034968224}{doi:10.1214/aoap/1034968224}.

\bibitem{EM2012}
M. Erbar and J. Maas,
\emph{Ricci curvature of finite Markov chains via convexity of the entropy},
Arch. Ration. Mech. Anal. \textbf{206} (2012), no.~3, 997--1038.
\href{https://doi.org/10.1007/s00205-012-0554-z}
{doi:10.1007/s00205-012-0554-z}.

\bibitem{EMT2015}
M. Erbar, J. Maas and P. Tetali,
\emph{Discrete Ricci curvature bounds for Bernoulli--Laplace and random
transposition models},
Ann. Fac. Sci. Toulouse Math. (6) \textbf{24} (2015), no.~4, 781--800.
\href{https://doi.org/10.5802/afst.1464}{doi:10.5802/afst.1464}.

\bibitem{Eriksson2026}
L. Eriksson,
\emph{Exact entropic Ricci curvature scaling order $\Theta(1/(n\log n))$
for random transpositions on $\mc{S}_n$ and negative-curvature collapse of
star transpositions},
Preprint,
\href{https://airr.science/papers/ARR-2026-7CSENQWT9N8GMTYS/versions/v1/}
{AIRR.SCIENCE}, version~1, 10 December 2026.

\bibitem{FM2016}
M. Fathi and J. Maas,
\emph{Entropic Ricci curvature bounds for discrete interacting systems},
Ann. Appl. Probab. \textbf{26} (2016), no.~3, 1774--1806.
\href{https://doi.org/10.1214/15-AAP1133}{doi:10.1214/15-AAP1133}.

\bibitem{LLY2011}
Y. Lin, L. Lu and S.-T. Yau,
\emph{Ricci curvature of graphs},
Tohoku Math. J. (2) \textbf{63} (2011), no.~4, 605--627.
\href{https://doi.org/10.2748/tmj/1325886283}
{doi:10.2748/tmj/1325886283}.

\bibitem{LV2009}
J. Lott and C. Villani,
\emph{Ricci curvature for metric-measure spaces via optimal transport},
Ann. of Math. (2) \textbf{169} (2009), no.~3, 903--991.
\href{https://doi.org/10.4007/annals.2009.169.903}
{doi:10.4007/annals.2009.169.903}.

\bibitem{Maas2011}
J. Maas,
\emph{Gradient flows of the entropy for finite Markov chains},
J. Funct. Anal. \textbf{261} (2011), no.~8, 2250--2292.
\href{https://doi.org/10.1016/j.jfa.2011.06.009}
{doi:10.1016/j.jfa.2011.06.009}.

\bibitem{NNS2016}
W. Neeranartvong, J. Novak and N. Sothanaphan,
\emph{A curved Brunn--Minkowski inequality for the symmetric group},
Electron. J. Combin. \textbf{23} (2016), no.~1, Paper P1.27, 19 pp.
\href{https://doi.org/10.37236/5429}{doi:10.37236/5429}.

\bibitem{Ollivier2009}
Y. Ollivier,
\emph{Ricci curvature of Markov chains on metric spaces},
J. Funct. Anal. \textbf{256} (2009), no.~3, 810--864.
\href{https://doi.org/10.1016/j.jfa.2008.11.001}
{doi:10.1016/j.jfa.2008.11.001}.

\bibitem{Pedrotti2025}
F. Pedrotti,
\emph{Contractive coupling rates and curvature lower bounds for Markov chains},
Ann. Appl. Probab. \textbf{35} (2025), no.~1, 196--250.
\href{https://doi.org/10.1214/24-AAP2113}{doi:10.1214/24-AAP2113}.

\bibitem{RS2023}
M. Rapaport and P.-M. Samson,
\emph{Criteria for entropic curvature on graph spaces},
Preprint, arXiv:2303.15874.
\href{https://arxiv.org/abs/2303.15874}{arXiv:2303.15874}.

\bibitem{Samson2017}
P.-M. Samson,
\emph{Transport-entropy inequalities on locally acting groups of permutations},
Electron. J. Probab. \textbf{22} (2017), paper no.~62, 1--33.
\href{https://doi.org/10.1214/17-EJP54}{doi:10.1214/17-EJP54}.

\bibitem{Samson2022}
P.-M. Samson,
\emph{Entropic curvature on graphs along Schr\"odinger bridges at zero temperature},
Probab. Theory Related Fields \textbf{184} (2022), no.~3--4, 859--937.
\href{https://doi.org/10.1007/s00440-022-01167-4}
{doi:10.1007/s00440-022-01167-4}.

\bibitem{Steinerberger2023}
S. Steinerberger,
\emph{Curvature on graphs via equilibrium measures},
J. Graph Theory \textbf{103} (2023), no.~3, 415--436.
\href{https://doi.org/10.1002/jgt.22925}{doi:10.1002/jgt.22925}.

\bibitem{Sturm2006}
K.-T. Sturm,
\emph{On the geometry of metric measure spaces. I},
Acta Math. \textbf{196} (2006), no.~1, 65--131.
\href{https://doi.org/10.1007/s11511-006-0002-8}
{doi:10.1007/s11511-006-0002-8}.

\bibitem{Teyssier2020}
L. Teyssier,
\emph{Limit profile for random transpositions},
Ann. Probab. \textbf{48} (2020), no.~5, 2323--2343.
\href{https://doi.org/10.1214/20-AOP1424}{doi:10.1214/20-AOP1424}.

\bibitem{Pitman2006}
J.~Pitman.
\newblock \emph{Combinatorial Stochastic Processes}.
\newblock Lecture Notes in Mathematics, vol.~1875.
Springer, 2006.

\end{thebibliography}
\end{document}